\documentclass[10pt,a4paper,reqno]{amsart}

\usepackage[T1]{fontenc}
\usepackage[utf8]{inputenc}
\usepackage[english]{babel}

\usepackage{amsmath,amssymb,amsfonts,amsthm}
\usepackage{mathtools}
\usepackage{mathrsfs}

\usepackage{graphicx}
\usepackage{xcolor}
\usepackage{enumitem}
\usepackage{booktabs}
\usepackage{microtype}

\usepackage[a4paper,margin=2.7cm]{geometry}

\usepackage[
    colorlinks=true,
    linkcolor=blue,
    citecolor=blue,
    urlcolor=blue
]{hyperref}

\makeatletter

\renewcommand{\section}{%
  \@startsection{section}{1}{\z@}%
  {2.5ex plus 1ex minus .2ex}%
  {1.3ex plus .2ex}%
  {\normalfont\large\bfseries}%
}

\renewcommand{\subsection}{%
  \@startsection{subsection}{2}{\z@}%
  {2ex plus .5ex minus .2ex}%
  {0.8ex plus .2ex}%
  {\normalfont\normalsize\bfseries}%
}

\renewcommand{\subsubsection}{%
  \@startsection{subsubsection}{3}{\z@}%
  {1.5ex plus .5ex minus .2ex}%
  {0.6ex plus .2ex}%
  {\normalfont\normalsize\bfseries}%
}

\makeatother

\theoremstyle{plain}
\newtheorem{theorem}{Theorem}[section]
\newtheorem{lemma}[theorem]{Lemma}
\newtheorem{proposition}[theorem]{Proposition}

\theoremstyle{definition}

\theoremstyle{remark}

\numberwithin{equation}{section}

\newcommand{\arxiv}[1]{\href{https://arxiv.org/abs/#1}{arXiv:#1}}

\begin{document}


\begin{center}

{\LARGE\bfseries
A sharp inclusion criterion for the Dirichlet domains of restricted fractional Laplacians \par}

\vspace{0.6cm}

{\large
Abdeldjalil Chattouh\par}

\vspace{0.35cm}

{\small
Department of Mathematics, Faculty of Sciences and Technology, Abbes Laghrour University of Khenchela, P.O. Box 1252, 40004 Khenchela, Algeria  \par

Laboratoire de Mathématiques et Intelligence Artificielle (LMIA), , Abbes Laghrour University of Khenchela,  Khenchela, Algeria.

\vspace{0.25cm}

email: 
\href{mailto:author@example.com}{chattouh.abdeljalil@univ-khenchela.dz }
\par}

\end{center}

\vspace{0.4cm}


\begin{quote}
\small

\noindent\textbf{Abstract.}
Let $D_{s,q}$ be the domain of the restricted fractional Laplacian
$(-\Delta)^s$ in $L^q(\Omega)$, with zero exterior condition on a smooth
bounded domain. For $0<a<b<1$ and $1<q<\infty$, we show that
$D_{b,q}$ embeds continuously into $D_{a,q}$ if and only if $2a<b+1/q$.
Grubb's regularity estimates give sufficiency. For necessity, a convexity
identity isolates a nonnegative exterior contribution and yields the
counterexample $d^b$, where $d$ agrees with the distance to the boundary
near $\partial\Omega$. On the unit ball the same threshold follows by
computing the fractional Laplacian of the torsion function.

\medskip


\medskip


\end{quote}

\vspace{0.3cm}

\begin{abstract}
Let $D_{s,q}$ be the domain of the restricted fractional Laplacian
$(-\Delta)^s$ in $L^q(\Omega)$, with zero exterior condition on a smooth
bounded domain. For $0<a<b<1$ and $1<q<\infty$, we show that
$D_{b,q}$ embeds continuously into $D_{a,q}$ if and only if $2a<b+1/q$.
Grubb's regularity estimates give sufficiency. For necessity, a convexity
identity isolates a nonnegative exterior contribution and yields the
counterexample $d^b$, where $d$ agrees with the distance to the boundary
near $\partial\Omega$. On the unit ball the same threshold follows by
computing the fractional Laplacian of the torsion function.
\end{abstract}
{\small\noindent\textbf{Keywords.} Fractional Laplacian, Dirichlet domain,
boundary regularity, transmission spaces.\par
\par}

\section{Introduction}\label{sec:introduction}

To treat a sum of elliptic operators on the domain of its principal
part, one first asks whether the graph norm of the principal part
controls the terms of lower order. For restricted fractional
Laplacians, even the Dirichlet problem with constant right-hand
side on a ball illustrates the difficulty. Its solution may cease
to belong to the operator domain when the order is lowered.

Let $\Omega\subset\mathbb R^N$ be a bounded $C^\infty$ domain,
$N\geq1$, and let $1<q<\infty$. Denote by $D_{s,q}$ the domain of
the realization $A_{s,q}$ of $(-\Delta)^s$ in $L^q(\Omega)$ with
zero exterior condition. Given $0<a<b<1$, we ask under what conditions
\begin{equation}\label{eq:intro-inclusion}
                         D_{b,q}\hookrightarrow D_{a,q}.
\end{equation}
Equivalently, we seek the range of $a$, $b$ and $q$ for which
\begin{equation}\label{eq:intro-comparison}
 \|P_a u\|_{L^q(\Omega)}
 \leq C\bigl(\|A_{b,q}u\|_{L^q(\Omega)}+\|u\|_{L^q(\Omega)}\bigr),
 \qquad u\in D_{b,q},
\end{equation}
where $P_a u$ denotes the restriction to $\Omega$ of $(-\Delta)^a$
applied to the zero extension of $u$.

On $\mathbb R^N$ the corresponding inclusion holds for every $a<b$,
since the domains are the Bessel potential spaces and
$H_q^{2b}(\mathbb R^N)\hookrightarrow H_q^{2a}(\mathbb R^N)$.
On a bounded domain,
the Dirichlet equation controls $(-\Delta)^b e^+u$ only in $\Omega$,
where $e^+u$ is the zero extension of $u$. Even for smooth data
one may have $e^+u\notin H_q^{2b}(\mathbb R^N)$.

The regularity of $e^+u$ depends on the behavior of $u$ near
$\partial\Omega$. For bounded data, Ros-Oton and Serra~\cite{RS}
proved that $u/\operatorname{dist}(\cdot,\partial\Omega)^b$ is
H\"older continuous up to the boundary. In the $L^q$ setting,
Grubb's characterization of the Dirichlet domain in terms of
transmission spaces~\cite{G15,G19} gives
\[
 e^+D_{b,q}\hookrightarrow H_q^\rho(\mathbb R^N)
 \qquad\text{for }0\leq\rho<\min\{2b,b+1/q\},
\]
see \cite[Remark~4.11]{G18}. Taking $\rho=2a$ yields
\eqref{eq:intro-comparison} whenever $2a<b+1/q$.
Is this condition necessary if the norm of $(-\Delta)^a e^+u$
is taken only over $\Omega$?

A related question in fractional Calder\'on--Zygmund theory is how
the integrability of the datum determines that of the fractional
derivatives of the solution. Abdellaoui, Fern\'andez, Leonori and
Younes~\cite{AFLY} studied this problem on smooth domains.
In particular, for $N\geq2$ and $2a<1$, they obtained precisely
the above threshold for the torsion function on the unit ball
\cite[Proposition~1.1]{AFLY}. Global Sobolev estimates on Lipschitz
domains were studied by Fu, Ma and Yang~\cite{FMY} and by Ma and
Yang~\cite{MY}. Here we fix the same integrability exponent for
both operators and consider the full domain $D_{b,q}$.

We prove that for each $b$ a single function suffices to test
\eqref{eq:intro-inclusion} on any smooth bounded domain. If $d$ is smooth and positive in $\Omega$
and agrees with the distance to $\partial\Omega$ near the boundary, then
\begin{equation}\label{eq:intro-sharp}
 D_{b,q}\hookrightarrow D_{a,q}
 \quad\Longleftrightarrow\quad d^b\in D_{a,q}
 \quad\Longleftrightarrow\quad 2a<b+\frac1q .
\end{equation}

Sufficiency follows from Grubb's estimates and a Fourier multiplier
argument. Necessity can be deduced from the barrier estimate of
Ros-Oton and Serra~\cite[Lemma~2.7]{RS17}. We give a direct proof
by writing $d^b=(d^a)^{b/a}$ and retaining the nonnegative remainder
in the convexity inequality of C\'ordoba and Mart\'inez~\cite{CM}.
The contribution from $\mathbb R^N\setminus\Omega$ alone yields the
lower bound $c\,d^{b-2a}$ for this remainder inside $\Omega$ near
$\partial\Omega$. Finally, Dyda's formula~\cite{Dyda}
gives an explicit verification of the threshold for the torsion
function on the ball in every dimension and for all $0<a<b<1$.

\section{Preliminaries}\label{sec:preliminaries}

Throughout the paper, $\Omega$ is a bounded $C^\infty$ domain in
$\mathbb R^N$, $N\geq1$, and $1<q<\infty$. We use $s\in(0,1)$ for a
single fractional exponent and reserve $a<b$ for the comparison.
The order of $(-\Delta)^s$ is $2s$. We distinguish regularity on
$\Omega$ from regularity of the extension by zero to $\mathbb R^N$.

\subsection{Bessel potential spaces and extension by zero}
\label{subsec:spaces}

For $\rho\geq0$, the Bessel potential space $H_q^\rho(\mathbb R^N)$
consists of the tempered distributions $U$ for which
\[
 \|U\|_{H_q^\rho(\mathbb R^N)}
 :=\left\|\mathcal F^{-1}
     \big[(1+|\xi|^2)^{\rho/2}\widehat U(\xi)\big]\right\|_{L^q(\mathbb R^N)}
 <\infty .
\]
Here $\widehat U=\mathcal F U$ denotes the Fourier transform with kernel $e^{-ix\cdot\xi}$.
In particular, $H_q^0(\mathbb R^N)=L^q(\mathbb R^N)$. We write
$\hookrightarrow$ for a continuous embedding. The spaces are nested
in the sense that $H_q^{\rho_2}\hookrightarrow H_q^{\rho_1}$ whenever
$0\leq\rho_1\leq\rho_2$.

Let $r^+$ denote restriction to $\Omega$ and $e^+$ extension by zero
of a function on $\Omega$. Following \cite[Eq.~(2.4)]{G18}, we use
\begin{equation}\label{eq:two-spaces}
 \begin{aligned}
 \overline H_q^\rho(\Omega)
   &:=\{r^+U\mid U\in H_q^\rho(\mathbb R^N)\},\\
 \dot H_q^\rho(\overline\Omega)
   &:=\{U\in H_q^\rho(\mathbb R^N)\mid
            \operatorname{supp}U\subseteq\overline\Omega\}.
 \end{aligned}
\end{equation}
The restriction space carries the quotient norm
\[
 \|u\|_{\overline H_q^\rho(\Omega)}
   =\inf_{r^+U=u}\|U\|_{H_q^\rho(\mathbb R^N)} .
\]
The supported space carries the norm inherited from $H_q^\rho(\mathbb R^N)$.
The dot in \eqref{eq:two-spaces} indicates a support condition.

A function in $\overline H_q^\rho(\Omega)$ has an extension of order
$\rho$, but its zero extension can have lower regularity. For instance,
the constant function $1$ on $\Omega$ admits a smooth compactly supported
extension, whereas $e^+1=\mathbf{1}_\Omega$ has a jump across the boundary
and does not belong to $H_q^1(\mathbb R^N)$. For $0\leq\rho<1/q$, however,
zero extension is an isomorphism
\begin{equation}\label{eq:small-extension}
 e^+\colon\overline H_q^\rho(\Omega)
                 \xrightarrow{\ \sim\ }\dot H_q^\rho(\overline\Omega)
\end{equation}
with inverse $r^+$ \cite[discussion following (2.4)]{G18}.

\subsection{The restricted fractional Laplacian}\label{subsec:operator}

On $\mathbb R^N$ we use the positive fractional Laplacian, normalized by
$\mathcal F((-\Delta)^s U)(\xi)=|\xi|^{2s}\widehat U(\xi)$ for
$U\in\mathcal S(\mathbb R^N)$. On $\Omega$ we write
\[
                          P_su=r^+(-\Delta)^s e^+u .
\]
For $u\in L^q(\Omega)$ this expression is understood in the sense of
distributions through
\begin{equation}\label{eq:Ps-dist}
 \langle P_su,\psi\rangle
  =\int_\Omega u(x)\,(-\Delta)^s(e^+\psi)(x)\,dx,
          \qquad \psi\in C_c^\infty(\Omega).
\end{equation}
Indeed, $e^+\psi$ is smooth and compactly supported in $\mathbb R^N$,
so its fractional Laplacian is bounded on $\Omega$.

If $u\in L^\infty(\Omega)\cap C^2(\Omega)$, then for $x\in\Omega$
we have the pointwise representation
\begin{equation}\label{eq:Ps-pv}
 P_su(x)=c_{N,s}\,\mathrm{p.v.}\!\int_{\mathbb R^N}
           \frac{e^+u(x)-e^+u(y)}{|x-y|^{N+2s}}\,dy,
 \qquad
 c_{N,s}=\frac{4^s\Gamma(N/2+s)}{\pi^{N/2}|\Gamma(-s)|}.
\end{equation}
Here $\Gamma$ is the gamma function. The principal value is obtained by
excluding $B_\varepsilon(x)$
and letting $\varepsilon\downarrow0$. Near $x$ the linear term in
Taylor's formula integrates to zero by symmetry, and the quadratic
remainder is integrable since $s<1$. The same argument is uniform
on compact subsets of $\Omega$. Integrating the truncated expression
against $\psi$ and using symmetry gives \eqref{eq:Ps-dist} in the limit.

We use the closed Dirichlet realization $A_{s,q}$ in $L^q(\Omega)$
given in \cite[Eq.~(4.35)]{G18}, namely
\begin{equation}\label{eq:dirichlet-domain}
 \begin{aligned}
 D_{s,q}:=D(A_{s,q})
 &=\{u\in L^q(\Omega)\mid e^+u\in\dot H_q^s(\overline\Omega),\
                               P_su\in L^q(\Omega)\},\\
 A_{s,q}u&=P_su,\qquad u\in D_{s,q}.
 \end{aligned}
\end{equation}
We equip $D_{s,q}$ with its graph norm
\begin{equation}\label{eq:graph}
 \|u\|_{D_{s,q}}:=\|u\|_{L^q(\Omega)}+\|A_{s,q}u\|_{L^q(\Omega)} .
\end{equation}
Only the restriction of $(-\Delta)^s e^+u$ to $\Omega$ is required to
belong to $L^q$. We keep the notation $P_su$ whenever membership of
$u$ in $D_{s,q}$ is still at issue.

Whole-space regularity of the zero extension gives a useful sufficient condition.

\begin{lemma}\label{lem:whole-space}
If $U\in\dot H_q^{2s}(\overline\Omega)$, then $r^+U\in D_{s,q}$ and
\begin{equation}\label{eq:whole-space}
 \|r^+U\|_{D_{s,q}}\leq C\|U\|_{H_q^{2s}(\mathbb R^N)} .
\end{equation}
\end{lemma}
\begin{proof}
The multiplier $m_s(\xi)=|\xi|^{2s}(1+|\xi|^2)^{-s}$ satisfies
$|\partial^\alpha m_s(\xi)|\leq C_\alpha|\xi|^{-|\alpha|}$ for
$\xi\ne0$ and $|\alpha|\leq\lfloor N/2\rfloor+1$, as is seen by
differentiating separately on $0<|\xi|\leq1$ and $|\xi|\geq1$.
The Mihlin multiplier theorem, applied to $(I-\Delta)^sU$, gives
\[
 \|(-\Delta)^sU\|_{L^q(\mathbb R^N)}
      \leq C\|U\|_{H_q^{2s}(\mathbb R^N)} .
\]
To identify the restriction, approximate $U$ in $H_q^{2s}$ by Schwartz
functions $U_j$. For $\psi\in C_c^\infty(\Omega)$, symmetry gives
\[
 \int_{\mathbb R^N}(-\Delta)^sU_j\,e^+\psi
 =\int_{\mathbb R^N}U_j\,(-\Delta)^s(e^+\psi).
\]
Both sides converge by H\"older's inequality, since
$(-\Delta)^s(e^+\psi)\in L^{q/(q-1)}(\mathbb R^N)$ by the same multiplier
estimate. As $U=e^+r^+U$ almost everywhere, \eqref{eq:Ps-dist} identifies
the restriction with $P_s(r^+U)$. Now $U\in\dot H_q^s(\overline\Omega)$,
so \eqref{eq:dirichlet-domain} and \eqref{eq:graph} give the claim.
\end{proof}

\subsection{Transmission spaces and regularity of the zero extension}
\label{subsec:transmission}

To apply Lemma~\ref{lem:whole-space} we need to know how much regularity
of $e^+u$ follows from $u\in D_{s,q}$. We recall the relevant part of
Grubb's description of this domain.

Let $\Lambda_+^{(-s)}$ be a support-preserving order-reducing operator
adapted to $\Omega$ as in \cite[Section~2.2]{G19}. Its relevant property
is the isomorphism
\[
 \Lambda_+^{(-s)}\colon \dot H_q^\sigma(\overline\Omega)
         \xrightarrow{\ \sim\ }\dot H_q^{\sigma+s}(\overline\Omega),
 \qquad \sigma\geq0 .
\]
The $s$-transmission space at regularity $2s$ is defined by
\cite[Eq.~(2.9)]{G19}
\begin{equation}\label{eq:transmission-space}
 H_q^{s(2s)}(\overline\Omega)
   :=\Lambda_+^{(-s)}e^+\overline H_q^s(\Omega).
\end{equation}
Thus $U=\Lambda_+^{(-s)}e^+v$ with $v\in\overline H_q^s(\Omega)$,
and we give $U$ the norm $\|v\|_{\overline H_q^s(\Omega)}$.
The zero extension of $v$ in this formula is initially taken in
$L^q$. Its additional regularity depends on $s$ and $q$.

\pagebreak[3]
\begin{proposition}[Grubb]\label{prop:one-order}
For $0<s<1$ and $1<q<\infty$, one has
\begin{equation}\label{eq:domain-identification}
                  e^+D_{s,q}=H_q^{s(2s)}(\overline\Omega)
\end{equation}
with equivalent norms. Moreover,
\begin{align}
 e^+D_{s,q}&=\dot H_q^{2s}(\overline\Omega)
                    &&\text{if }s<1/q,\label{eq:below}\\
 e^+D_{s,q}&\hookrightarrow\dot H_q^\rho(\overline\Omega)
                    &&\text{if }s\geq1/q,\quad 0\leq\rho<s+1/q .
                    \label{eq:above}
\end{align}
Here $e^+D_{s,q}$ carries the graph norm of $D_{s,q}$.
\end{proposition}
\begin{proof}
Equation~\eqref{eq:domain-identification} is \cite[Theorem~2.2, Eq.~(2.16)]{G19}
with $r=0$. The graph space is complete since $A_{s,q}$ is closed.
The space in \eqref{eq:transmission-space} is complete in the transported
norm. Both embed continuously in $L^q(\mathbb R^N)$, so the identity
between them has closed graph in both directions.

For clarity, we derive the regularity statements of
\cite[Remark~4.11, Eq.~(4.36)]{G18} from \eqref{eq:transmission-space}.
If $s<1/q$, \eqref{eq:small-extension} gives
$e^+\overline H_q^s(\Omega)=\dot H_q^s(\overline\Omega)$.
Applying $\Lambda_+^{(-s)}$ proves \eqref{eq:below}.
If $s\geq1/q$, take $0\leq\sigma<1/q$. We have
\[
 \overline H_q^s(\Omega)\hookrightarrow\overline H_q^\sigma(\Omega)
  \xrightarrow{\ e^+\ }\dot H_q^\sigma(\overline\Omega)
  \xrightarrow{\ \Lambda_+^{(-s)}\ }\dot H_q^{s+\sigma}(\overline\Omega).
\]
Taking $\sigma$ arbitrarily close to $1/q$ and using the nesting of
the spaces proves \eqref{eq:above}.
\end{proof}

In terms of the graph norm, for $u\in D_{s,q}$ we obtain
\begin{equation}\label{eq:zero-regularity}
 \|e^+u\|_{H_q^\rho(\mathbb R^N)}
 \leq C_\rho\bigl(\|u\|_{L^q(\Omega)}+\|A_{s,q}u\|_{L^q(\Omega)}\bigr)
\end{equation}
whenever $0\leq\rho<\min\{2s,s+1/q\}$, and also at $\rho=2s$ if
$s<1/q$. At $s=1/q$ we may take $\rho=2s-\varepsilon$ for every
$0<\varepsilon<2s$. The strict inequality in \eqref{eq:small-extension}
precludes taking $\varepsilon=0$ in this argument.

\subsection{Boundary behavior and powers of the distance}
\label{subsec:distance}

Write $\delta(x)=\operatorname{dist}(x,\partial\Omega)$ and
$\Omega_\eta=\{x\in\Omega\mid\delta(x)<\eta\}$. Choose
$d\in C^\infty(\overline\Omega)$ positive in $\Omega$ and equal to
$\delta$ in $\Omega_\eta$ for some sufficiently small $\eta>0$.

The counterexample uses the following property for all $0<s<1$,
including $s=1/q$,
\begin{equation}\label{eq:profiles}
             d^s h\in D_{s,q}\qquad(h\in C^\infty(\overline\Omega)).
\end{equation}
Indeed, \cite[Eq.~(2.13)]{G19} places $e^+(d^s h)$ in
$H_q^{s(2s)}(\overline\Omega)$, so \eqref{eq:domain-identification} applies.
We will also need two elementary consequences of the geometry near
$\partial\Omega$.

\begin{lemma}\label{lem:collar}
For $\eta>0$ sufficiently small and $\beta\in\mathbb R$,
\begin{equation}\label{eq:integrability}
 d^\beta\in L^q(\Omega_\eta)
                  \quad\Longleftrightarrow\quad q\beta>-1 .
\end{equation}
Moreover, for $0<s<1$ there are constants $c,C>0$ such that
\begin{equation}\label{eq:exterior}
 c\,d(x)^{-2s}\leq
      \int_{\mathbb R^N\setminus\Omega}\frac{dy}{|x-y|^{N+2s}}
      \leq C\,d(x)^{-2s},\qquad x\in\Omega_\eta .
\end{equation}
\end{lemma}
\begin{proof}
Let $\nu(z)$ be the outward unit normal at $z\in\partial\Omega$.
For sufficiently small $\eta$, the coordinates $x=z-r\nu(z)$,
$0<r<\eta$, parametrize $\Omega_\eta$ with $d(x)=r$. The Jacobian
is bounded above and below by positive constants. Thus the integral
of $d^{q\beta}$ over $\Omega_\eta$ is finite precisely when
$\int_0^\eta r^{q\beta}\,dr$ is finite. At $q\beta=-1$ the divergence
is logarithmic. For $N=1$ the same calculation applies at each endpoint.

For the upper bound in \eqref{eq:exterior}, integrate over
$\mathbb R^N\setminus B_r(x)$, which contains the exterior of $\Omega$.
For the lower bound, the uniform exterior ball condition gives
$B_{r/2}(z+r\nu(z))\subset\mathbb R^N\setminus\Omega$ after decreasing
$\eta$ if necessary. On this ball $|x-y|\leq5r/2$. Its contribution
is at least $(5r/2)^{-N-2s}|B_{r/2}|=c\,r^{-2s}$.
\end{proof}

\subsection{A convexity identity}\label{subsec:convexity}

In \eqref{eq:Ps-pv}, the integrals over $\Omega$ and its exterior can
have opposite signs. To obtain a lower bound from the exterior alone,
we first form a difference whose integrand is nonnegative. The next
identity is the remainder in the convexity inequality of C\'ordoba
and Mart\'inez \cite{CM}.

\begin{lemma}\label{lem:convex}
Let $v\in L^\infty(\Omega)\cap C^2(\Omega)$ be positive in $\Omega$.
Set $V=e^+v$ and let $\gamma>1$. For $x\in\Omega$,
\begin{equation}\label{eq:convexity}
 \begin{aligned}
 &\gamma v(x)^{\gamma-1}P_s v(x)-P_s(v^\gamma)(x)\\
 &\qquad=c_{N,s}\int_{\mathbb R^N}
       \frac{R_\gamma(V(x),V(y))}{|x-y|^{N+2s}}\,dy ,
 \end{aligned}
\end{equation}
where $R_\gamma(t,r)=r^\gamma-t^\gamma-\gamma t^{\gamma-1}(r-t)$
for $t,r\geq0$. The integral is absolutely convergent and nonnegative.
\end{lemma}
\begin{proof}
Subtract the truncated integrals in \eqref{eq:Ps-pv}. Since
$e^+(v^\gamma)=V^\gamma$, the resulting numerator is $R_\gamma(V(x),V(y))$.
Convexity gives $R_\gamma\geq0$. For fixed $x\in\Omega$, $V$ is twice
continuously differentiable and bounded away from zero near $x$.
Taylor's formula therefore gives $R_\gamma(V(x),V(y))=O(|x-y|^2)$
as $y\to x$. Since $s<1$, this yields local integrability. Away from
$x$, boundedness of $V$ suffices. Passing to the limit proves
\eqref{eq:convexity}.
\end{proof}

For $y\notin\Omega$ the numerator in \eqref{eq:convexity} reduces
to $(\gamma-1)v(x)^\gamma$. This is the term to which
\eqref{eq:exterior} will be applied in Section~4.

\subsection{Boundary limits of the hypergeometric function}\label{subsec:dyda}

The explicit calculation in Section~\ref{sec:ball} uses the Gauss
hypergeometric function. For $A,B\in\mathbb R$, $C>0$ and $0\leq z<1$,
write
\[
 F(z)={}_2F_1(A,B;C;z)=\sum_{j=0}^\infty
 \frac{(A)_j(B)_j}{(C)_j}\frac{z^j}{j!},
 \qquad (A)_j=\prod_{k=0}^{j-1}(A+k),\quad (A)_0=1.
\]
If $B=0$ then $F\equiv1$. Otherwise, in the range $A>0$, $-1<B<0$
needed below, put $\sigma=A+B-C$. For $\sigma<0$, Gauss's summation
formula gives
\begin{equation}\label{eq:gauss-sum}
 \lim_{z\uparrow1}F(z)=
 \frac{\Gamma(C)\Gamma(-\sigma)}{\Gamma(C-A)\Gamma(C-B)}
\end{equation}
when the gamma factors are finite. For $\sigma\geq0$ the corresponding
limits are
\begin{equation}\label{eq:gauss}
 F(z)\sim\frac{\Gamma(C)}{\Gamma(A)\Gamma(B)}
 \begin{cases}
  \log\!\dfrac{1}{1-z}, &\sigma=0,\\[4pt]
  \Gamma(\sigma)(1-z)^{-\sigma}, &\sigma>0,
 \end{cases}\qquad z\uparrow1 .
\end{equation}
See \cite[Eqs.~(15.4.20), (15.4.21) and (15.4.23)]{DLMF}.

\section{Comparison of the Dirichlet domains}\label{sec:comparison}

Fix $0<a<b<1$ and $1<q<\infty$. The condition
on the zero extension in \eqref{eq:dirichlet-domain} passes from
order $b$ to order $a$. Indeed, if $u\in D_{b,q}$, then
\[
 e^+u\in\dot H_q^b(\overline\Omega)
        \subseteq\dot H_q^a(\overline\Omega).
\]
For such a function, the definition of the lower-order domain gives
\begin{equation}\label{eq:membership-test}
 u\in D_{a,q}\quad\Longleftrightarrow\quad
 P_a u=r^+(-\Delta)^a e^+u\in L^q(\Omega).
\end{equation}
We obtain a sufficient condition for this integrability by estimating
the zero extension on the whole space.

\begin{theorem}\label{thm:comparison}
Let $\Omega\subset\mathbb R^N$ be a bounded $C^\infty$ domain.
Suppose that $0<a<b<1$, $1<q<\infty$ and
\begin{equation}\label{eq:comparison-condition}
                         2a<b+\frac1q .
\end{equation}
Then $D_{b,q}\hookrightarrow D_{a,q}$. More precisely, there exists
a constant $C=C(\Omega,N,a,b,q)>0$ such that, for every $u\in D_{b,q}$,
\begin{equation}\label{eq:comparison-fractional}
 \|A_{a,q}u\|_{L^q(\Omega)}
 \leq C\bigl(\|u\|_{L^q(\Omega)}+\|A_{b,q}u\|_{L^q(\Omega)}\bigr).
\end{equation}
\end{theorem}

\begin{proof}
Let $u\in D_{b,q}$. By Proposition~\ref{prop:one-order}, the graph norm
of $u$ controls the $H_q^\rho(\mathbb R^N)$ norm of $e^+u$ for every
\[
                   0\leq\rho<\min\{2b,b+1/q\}.
\]
Since $a<b$ and \eqref{eq:comparison-condition} holds, $2a$ lies
strictly below both bounds. We may therefore take
$\rho=2a$ in \eqref{eq:zero-regularity} with $s=b$ and obtain
\begin{equation}\label{eq:comparison-extension}
 \|e^+u\|_{H_q^{2a}(\mathbb R^N)}
 \leq C\bigl(\|u\|_{L^q(\Omega)}+\|A_{b,q}u\|_{L^q(\Omega)}\bigr).
\end{equation}
As $e^+u$ is supported in $\overline\Omega$, it belongs to
$\dot H_q^{2a}(\overline\Omega)$. Applying Lemma~\ref{lem:whole-space}
with $s=a$ and $U=e^+u$ now yields $r^+U=u\in D_{a,q}$ and
\[
 \|u\|_{D_{a,q}}
 \leq C\|e^+u\|_{H_q^{2a}(\mathbb R^N)}
 \leq C'\|u\|_{D_{b,q}} .
\]
This proves the continuous inclusion and, by the definition of the
graph norm, \eqref{eq:comparison-fractional}.
\end{proof}

For fixed $a$ and $b$, the range of exponents covered by
Theorem~\ref{thm:comparison} depends on the sign of $2a-b$.
If $2a\leq b$, the comparison holds for all $1<q<\infty$.
If $2a>b$, condition \eqref{eq:comparison-condition} is equivalent to
\[
                         1<q<\frac{1}{2a-b}.
\]
Since $2a-b<a<1$, this interval always contains exponents
arbitrarily close to one.

Two borderline cases deserve attention. When $b=1/q$,
we still have $2a<2b=b+1/q$, so the proof applies without change.
When $2a=b+1/q$, estimate \eqref{eq:zero-regularity} no longer yields
\eqref{eq:comparison-extension}. Failure of the whole-space estimate alone would leave
\eqref{eq:membership-test} undecided. We therefore examine $P_a u$
as the boundary is approached from inside $\Omega$.

\clearpage
\section{Sharp criterion for domain inclusion}\label{sec:sharp}

For necessity we use a single test function for every $q$. Let $d$ be
the smooth function fixed in Section~\ref{subsec:distance}.

\begin{theorem}\label{thm:sharp}
Let $\Omega\subset\mathbb R^N$ be a bounded $C^\infty$ domain,
$0<a<b<1$ and $1<q<\infty$. Then
\begin{equation}\label{eq:sharp-criterion}
 D_{b,q}\hookrightarrow D_{a,q}
       \quad\Longleftrightarrow\quad 2a<b+\frac1q .
\end{equation}
More precisely, if $2a\geq b+1/q$, then
\begin{equation}\label{eq:counterexample}
                  d^b\in D_{b,q}\setminus D_{a,q}.
\end{equation}
\end{theorem}

\begin{proof}
Theorem~\ref{thm:comparison} proves sufficiency. Suppose now that
$2a\geq b+1/q$. Set
\[
 u=d^b,\qquad v=d^a,\qquad \gamma=\frac ba>1,
 \qquad\text{so that}\qquad u=v^\gamma .
\]
By \eqref{eq:profiles} with $h=1$, we have $u\in D_{b,q}$ and
$v\in D_{a,q}$. In view of \eqref{eq:membership-test}, it remains
to show that $P_a u\notin L^q(\Omega)$.

The interior and exterior contributions to $P_a u$ may cancel.
We avoid this cancellation by applying Lemma~\ref{lem:convex} to $v$,
which is bounded, smooth and positive in $\Omega$. With $s=a$ and
$V=e^+v$, we obtain for $x\in\Omega$
\begin{equation}\label{eq:sharp-remainder}
 \begin{aligned}
 \mathcal R(x)
  &:=\gamma d(x)^{b-a}P_a v(x)-P_a u(x)\\
  &=c_{N,a}\int_{\mathbb R^N}
      \frac{R_\gamma(V(x),V(y))}{|x-y|^{N+2a}}\,dy .
 \end{aligned}
\end{equation}
Here $R_\gamma(t,r)=r^\gamma-t^\gamma-\gamma t^{\gamma-1}(r-t)$
is nonnegative for $t,r\geq0$ by convexity.
For $y\notin\Omega$, we have $V(y)=0$ and hence
\[
 R_\gamma(V(x),0)=(\gamma-1)v(x)^\gamma=(\gamma-1)d(x)^b .
\]
Retaining only the exterior part of the integral and using
\eqref{eq:exterior}, we find, for $x\in\Omega_\eta$,
\begin{equation}\label{eq:sharp-bound}
 \mathcal R(x)\geq c_{N,a}(\gamma-1)d(x)^b
       \int_{\mathbb R^N\setminus\Omega}\frac{dy}{|x-y|^{N+2a}}
       \geq c\,d(x)^{b-2a}.
\end{equation}
Since $q(b-2a)\leq-1$, integration in the normal coordinates of
Lemma~\ref{lem:collar} gives
\[
 \int_{\Omega_\eta}|\mathcal R(x)|^q\,dx
       \geq C\int_0^\eta r^{q(b-2a)}\,dr=\infty .
\]
At $2a=b+1/q$ the last integral diverges logarithmically.

Since $P_a v=A_{a,q}v\in L^q(\Omega)$ and $b>a$, the function
$\gamma d^{b-a}P_a v$ belongs to $L^q(\Omega)$. As
$\mathcal R\notin L^q(\Omega)$, identity \eqref{eq:sharp-remainder}
forces $P_a u\notin L^q(\Omega)$. This proves \eqref{eq:counterexample}.
\end{proof}

\smallskip
\noindent\emph{Relation to the barrier estimate of Ros-Oton and Serra.}
When $2a\geq b+1/q$, we have $0<b-a<a$. Choose $b-a<\alpha<a$.
Our $d$ satisfies \cite[Definition~2.1]{RS17}. Taking $s=a$ and
$\varepsilon=b-a$ in \cite[Lemma~2.7]{RS17} gives, locally near a
boundary point,
\[
               -P_a(d^b)\geq c\,\delta^{b-2a}-C .
\]
Here their isotropic operator is a positive multiple of $-P_a$.
Since $b-2a<0$, this estimate also implies \eqref{eq:counterexample}
by integration in one boundary patch. The proof above obtains the
obstruction directly from the exterior part of the convexity remainder.

\section{The case of the unit ball}\label{sec:ball}

On the unit ball $B=B_1(0)\subset\mathbb R^N$, the torsion function
alone determines the threshold in \eqref{eq:sharp-criterion}.
Fix $0<b<1$, put $c=N/2$ and set
\[
 u_b(x)=(1-|x|^2)^b,\quad x\in B,\qquad
 e^+u_b(x)=(1-|x|^2)_+^b,\quad x\in\mathbb R^N .
\]
The quotient $u_b/d^b$ is smooth in $B$ and equals $(1+|x|)^b$ near
$\partial B$. It therefore extends smoothly to $\overline B$, so
\eqref{eq:profiles} gives $u_b\in D_{b,q}$ for every $1<q<\infty$.

With the sign in \eqref{eq:Ps-pv}, Dyda's formula \cite[Theorem~1]{Dyda}
gives, for $0<s<1$ and $x\in B$,
\begin{equation}\label{eq:ball-formula}
 P_s u_b(x)=K_{s,b}\,{}_2F_1(c+s,s-b\,;\,c\,;\,|x|^2),
 \qquad K_{s,b}=\frac{4^s\Gamma(c+s)\Gamma(1+b)}
                         {\Gamma(c)\Gamma(1+b-s)} .
\end{equation}
At $s=b$ the second parameter vanishes and the series reduces to $1$.
Hence $P_bu_b=K_{b,b}$ in $B$, and the torsion function is $u_b/K_{b,b}$.

\begin{proposition}\label{prop:ball}
Let $0<a<b<1$ and $1<q<\infty$. Then
\begin{equation}\label{eq:ball-test}
 u_b\in D_{a,q}
 \quad\Longleftrightarrow\quad P_a u_b\in L^q(B)
 \quad\Longleftrightarrow\quad 2a<b+\frac1q .
\end{equation}
\end{proposition}
\begin{proof}
The first equivalence follows from \eqref{eq:membership-test}.
For the second, write $z=|x|^2$ and $\sigma=2a-b$. Since
$(c+a)+(a-b)-c=\sigma$, the behavior of the hypergeometric function
in \eqref{eq:ball-formula} at $s=a$ depends on the sign of $\sigma$.

\emph{If $\sigma<0$,} the summation formula \eqref{eq:gauss-sum} gives the finite limit
\[
 \lim_{|x|\uparrow1}P_a u_b(x)
   = K_{a,b}\frac{\Gamma(c)\Gamma(b-2a)}
                      {\Gamma(-a)\Gamma(c+b-a)} .
\]
Thus $P_a u_b$ extends continuously to $\overline B$ and is bounded.

\emph{If $\sigma\geq0$,} set
\[
 L_{a,b}=\frac{4^a\Gamma(1+b)}
                {\Gamma(1+b-a)\Gamma(a-b)}<0 ,
\]
where the sign follows from $-1<a-b<0$. Applying \eqref{eq:gauss} with parameters
$(c+a,a-b,c)$ and multiplying by $K_{a,b}$ yields
\begin{equation}\label{eq:ball-asymptotics}
 P_a u_b(x)\sim
 \begin{cases}
 L_{a,b}\log\!\dfrac{1}{1-z}, & \sigma=0,\\[5pt]
 L_{a,b}\Gamma(\sigma)(1-z)^{-\sigma}, & \sigma>0,
 \end{cases}
 \qquad z\uparrow1 .
\end{equation}
Here $1-z=(1+|x|)\delta(x)$, where $\delta(x)=1-|x|$.
For $\sigma=0$ we have $P_a u_b\in L^q(B)$ for every finite $q>1$,
since $\int_0^1|\log r|^q\,dr<\infty$.
For $\sigma>0$ the coefficient in \eqref{eq:ball-asymptotics} is
nonzero, so $|P_a u_b|$ is bounded above and below near $\partial B$
by positive multiples of $\delta^{-\sigma}$. By \eqref{eq:integrability},
integrability is equivalent to $q\sigma<1$, as claimed.
\end{proof}

For $N\geq2$ and $2a<1$, the interior integrability range agrees with
Abdellaoui et al.~\cite[Proposition~1.1]{AFLY}, with $s=b$ and $t=2a$
in their notation. The calculation also applies in dimension one and
for $1\leq2a<2b$.

At $2a=b$ the logarithmic singularity of $P_a u_b$ is integrable
to every finite power. At $2a=b+1/q$, the integral of $|P_a u_b|^q$
diverges logarithmically. Thus a constant right-hand side suffices
to disprove inclusion throughout the excluded range. In the admissible
range, Theorem~\ref{thm:comparison} gives the comparison on all of $D_{b,q}$.

\section{Conclusion}\label{sec:conclusion}

For the restricted fractional Laplacian on a smooth bounded domain,
we have shown that, for $0<a<b<1$ and $1<q<\infty$,
\[
 D_{b,q}\hookrightarrow D_{a,q}
 \quad\Longleftrightarrow\quad 2a<b+\frac1q .
\]
The regularity of the zero extension gives sufficiency. For necessity,
a convexity argument shows that the single function $d^b$ violates
the inclusion throughout the excluded range, including the endpoint.

One consequence is that, for $b>1/q$, the inclusion fails for every
$a<b$ sufficiently close to $b$. The calculation on the unit ball
locates the obstruction precisely. At $2a=b+1/q$, the lower-order
fractional Laplacian of the torsion function has magnitude comparable
to $\delta^{-1/q}$ near the boundary. Its $q$th power therefore has
a logarithmically divergent integral, even though the datum is constant.

This borderline behavior suggests two further questions. At
$2a=b+1/q$, does the estimate
\[
 \|P_a u\|_{L^{q,\infty}(\Omega)}
 \leq C\|u\|_{D_{b,q}},\qquad u\in D_{b,q},
\]
hold in weak $L^q$ on every smooth bounded domain? More generally,
when $2a\geq b+1/q$, can one characterize the intersection
$D_{b,q}\cap D_{a,q}$ by a boundary condition on the quotient
$u/d^b$? In particular, is the vanishing of its boundary trace
necessary and sufficient for $u\in D_{b,q}$ to belong to $D_{a,q}$?

\end{document}